\documentclass[11pt, leqno]{amsart}
\usepackage{amsmath,amsthm,amsfonts,amssymb,amscd,tikz}

\newcommand{\bbC}{{\mathbb C}}

\newcommand{\bbZ}{{\mathbb Z}}

\newcommand{\bbQ}{{\mathbb Q}}

\newtheorem{thm}{Theorem}[section]
\newtheorem{quest}[thm]{Question}
\newtheorem{example}[thm]{Example}

\newtheorem{cor}[thm]{Corollary}

\newtheorem{prop}[thm]{Proposition}
\newtheorem{lemma}[thm]{Lemma}

\newtheorem{remark}[thm]{Remark}

\newtheorem{defn}[thm]{Definition}

\newtheorem*{claim*}{Claim}
\numberwithin{equation}{section}

\begin{document}

\title{Integrability of formal vector fields}
\author{Dmitry R. Leshchiner}
\author{Valery A. Lunts}

\address{17 Hope Rd.
South Yarmouth, MA 02664, USA}

\email{leshch6@gmail.com}

\address{Department of Mathematics,
Indiana University,
Bloomington, IN
47405,
U.S.A.\\
National Research University Higher School of Economics, Moscow, Russia}

\email{vlunts@iu.edu}

\begin{abstract} Given a field $K$ and a $K$-derivation $\xi$ of the power series ring $K[[x,y]]$ we call $\xi$ {\it integrable} if it has a first integral $F$ in the field of fractions of $K[[x,y]]$. In case the eigenvalues of the linear part of $\xi$ are not both zero, we give a simple necessary and sufficient condition for the integrability of $\xi$ in terms of the Poincare-Dulac coordinates for $\xi$.

We also discuss the relation between integrability of a vector field in characteristic zero and that of its reductions into finite characteristic. 
\end{abstract}

\maketitle


\section{Introduction}\label{form of probl}

Let $K$ be a field and let $\xi $ be a $K$-derivation of the power series ring $K[[x,y]]$, i.e.
$$\xi =f(x,y)\partial _x+g(x,y)\partial _y,\quad f,g\in K[[x,y]]$$
We will call $\xi$ a {\it (formal) vector field}.
We assume that $f(0,0)=g(0,0)=0$, so that
$$\xi =(\alpha x +\beta y +higher)\partial _x+(\gamma x+\delta y+higher )\partial _y$$
We put $\xi _l:= (\alpha x +\beta y)\partial _x+(\gamma x+\delta y)\partial _y$ and call it the {\it linear part} of $\xi$.

Notice that the linear part $\xi_l$ defines an endomorphism of the "cotangent" vector space $Kx\oplus Ky$. Let $a,b$ be its eigenvalues. These are the eigenvalues of the matrix
$$\left(\begin{matrix} \alpha & \beta \\
                       \gamma & \delta
                       \end{matrix}\right)
                       $$

\noindent{\bf Assumption.} In this paper we assume that $(a,b)\neq (0,0)$, say $b\neq 0$, and define $\lambda :=a/b$.

\subsection{} The derivation $\xi$ extends to a derivation of the field of fractions $Frac K[[x,y]]$ and we denote by $(Frac K[[x,y]])^\xi \subset Frac K[[x,y]]$ (resp. $K[[x,y]]^\xi \subset K[[x,y]]$) the subfield (resp. the subring) of $\xi$-invariant elements, i.e. those $H(x,y)$ which are annihilated by $\xi$. By definition $K\subset (Frac K[[x,y]])^\xi$.
If $char K=p>0$, then also $Frac K[[x^p,y^p]]\subset (Frac K[[x,y]])^\xi$.

\begin{defn}\label{defn of first integral} An element $H(x,y)=F(x,y)/G(x,y)\in Frac K[[x,y]]$ is called a {\rm first integral} for $\xi$ if $\xi H=0$ and in addition the differential $dH\neq 0$.

We call the vector field $\xi$ {\bf integrable} if it has a first integral.
\end{defn}

If $\xi$ is integrable, then for any $h(x,y)\in K[[x,y]]$ the vector field $h\xi$ is also integrable.

\begin{example}\label{simple ex} Assume that $\xi$ is a linear vector field
$$\xi =ax\partial _x+by\partial _y$$
where $\lambda =a/b$ belongs to the prime field ($\bbQ$ or ${\bf F}_p$).
Then $\xi$ is integrable. Indeed, multiplying $\xi$ by a scalar, we may assume that $a,b$ are integers. Then $F=x^b/y^a$ is a first integral for $\xi$.
\end{example}

Let $\xi =h(x,y)\xi _l$ for some $h(x,y)\in K[[x,y]]$ and assume that the linear vector field $\xi_l$ is as in Example \ref{simple ex}. Then $\xi$ is integrable. Our main result asserts that the converse is also true. Namely we prove the following theorem.

\begin{thm}\label{main} Let $\xi$ be an integrable vector field. Let $a,b$ be the eigenvalues of its linear part $\xi_l$, $b\neq 0$. Then

(1) $\lambda =a/b$ belongs to the prime field ($\bbQ$ or ${\bf F}_p$).
If moreover $a,b\in K$, then after a linear change of coordinates the linear part of $\xi $ becomes diagonal $\xi _l=ax\partial _x+by\partial _y$. (Hence $\xi _l$ is also integrable). 

(2) There exists a coordinate system $z,w$ and $h(z,w)\in K[[z,w]]$ in which
\begin{equation}\label{mult of lin} \xi= h(z,w)\xi _l
\end{equation}
More precisely, the equation \eqref{mult of lin} holds in any Poincare-Dulac coordinate system $z,w$ for $\xi$ (Theorem \ref{PD}).
\end{thm}

\begin{remark} Note that for an integrable vector field $\xi$ the proportionality \eqref{mult of lin} need not hold in an arbitrary coordinate system. For example, the vector field $\xi =x(\partial _x+y\partial _y)$ has a first integral $F(x,y)=ye^{-x}\in \bbQ [[x,y]]$, but is not proportional to its linear part $\xi _l=x\partial _x$. 
\end{remark}

This theorem follows from Theorems \ref{easy necessary} and \ref{second main result} below. An application of this result is given in Theorem 
\ref{thm applic}.

\subsection{Previous related work} In the paper \cite{MaMou} the authors consider local holomorphic vector fields $\eta$ and provide a criterion for $\eta$ to have a {\it holomorphic} first integral. This criterion is formulated in terms of the topology of the local foliation defined by $\eta$. They also mention that there is no known topological criterion for $\eta$ to have a {\it meromorphic} local first integral.

As far as we know Theorem \ref{main} in new even in case $K=\bbC$.

\section{A first necessary condition for integrability}

Here we prove the first part of Theorem \ref{main}.

\begin{thm}\label{easy necessary} Suppose that the vector field $\xi $ is integrable. Then $\lambda =a/b$ belongs to the prime subfield of $K$ ($\bbQ $ or ${\bf F}_p$). If moreover $a,b\in K$, then the linear operator $\xi _l$ is diagonalizable, i.e. after a linear change of variables we have
$$\xi _l=ax\partial _x+by\partial _y$$
(hence $\xi _l$ is also integrable). 
\end{thm}

\begin{proof} In order to prove that $\lambda$ belongs to the prime field we may and will assume (by enlarging $K$ if necessary) that $a,b\in K$.
Then after a linear change of variables we may assume that $\xi _l$ is in Jordan form, i.e.

\begin{equation}\label{ss case} \xi _l=ax\partial _x+by\partial _y,\quad b\neq 0
\end{equation}
or
\begin{equation}\label{non-ss case} \xi _l=(ax+y)\partial _x+ay\partial _y,\quad a\neq 0
\end{equation}

We first prove the theorem if $charK=0$.

Assume by contradiction that $\lambda \notin \bbQ$. Then there are no resonant monomials $x^my^n$ (Definition \ref{defn of reson}). Hence by Theorem \ref{Poincare thm} there exists a change of variables $z=x+higher,\ w=y+higher$ so that in new coordinates the vector field $\xi$ is equal to its linear part: $\xi =\xi _l$.

Also in case \eqref{non-ss case} there are no resonant monomials. Thus similarly after a change of variables we may assume that $\xi =\xi _l$.

\begin{lemma}\label{invar ideals} Assume that $charK=0$ and $\xi=\xi _l$ is as in \eqref{ss case} or \eqref{non-ss case}.

Let $I\subset K[[x,y]]$ be a nonzero principal prime ideal such that $\xi (I)\subset I$. Then the following holds.

(1) In case \eqref{ss case} suppose that $\lambda =a/b\notin
\bbQ$. Then $I=(x)$ or $I=(y)$.

(2) In case \eqref{non-ss case} we have $I=(y)$.
\end{lemma}

\begin{proof}
In case (1) each monomial $x^my^n$ is an eigenvector for $\xi$ with the eigenvalues $am+bn$. Our assumption implies that all these eigenvalues are distinct.
Let $F=\sum _{ij}a_{ij}x^iy^j\in I$. Then every monomials $x^iy^j$, such that $a_{ij}\neq 0$, also belongs to $I$. Indeed, for every $N>0$ there exists a polynomial $p_N$ with coefficients in $K$, such that $p_N(\xi)(x^iy^j)=x^iy^j$ and $p_N(\xi)(x^sy^t)=0$ for all $(s,t)\neq (i,j)$, $s+t\leq N$. Then the sequence $\{p_N(\xi)(F)\}_N$ converges to $a_{ij}x^iy^j$ in the ${\bf m}$-adic topology, where ${\bf m}=(x,y)$. By Artin-Rees lemma (Corollary 10.20 in \cite{AtMc}) the ideal $I$ is closed in the ${\bf m}$-adic topology, so
$a_{ij}x^iy^j\in I$.

Recall that the algebra $K[[x,y]]$ is a unique factorization domain (Chapter IV, Theorem 9.3 \cite{La}).

Since $I$ is a nonzero principal prime ideal, it is of the form $I=(F)$ for an irreducible power series $F\in K[[x,y]]$. Let $x^iy^j$ be a monomial, which appears in $F$. Then $x^iy^j\in I$. So  $x^iy^j$ is a multiple of $F$, i.e. $x^iy^j=GF$ for some $G\in K[[x,y]]$. Since the ring $K[[x,y]]$ is a unique factorization domain we have $F=ux$ or $F=uy$ for a unit $u\in K[[x,y]]$. So $I=(x)$ or $I=(y)$.

Let us treat case (2). Let $F\in K[[x,y]]$ be an irreducible power series such that $I=(F)$. Then $F=F_k+F_{k+1}+...$, where $F_s$ is a homogeneous polynomial of total degree $s$, $F_k\neq 0$, $k>0$. We have $\xi (x^iy^j)=a(i+j)x^iy^j+ix^{i-1}y^{j+1}$. This implies that for every $N>0$ there exists a polynomial $p_N(\xi)$ such that $p_N(\xi)(F_k)=y^k$ and $p_N(\xi)(F_s)=0$ for all $s\leq N$. Now we argue as in case (1) to conclude that $y^k\in I$, i.e. $y^k=GF$ for some $G\in K[[x,y]]$ which implies that $I=(y)$.
\end{proof}
Let $H=F/G\in FracK[[x,y]]$ be a first integral for $\xi$. Let $F=f_1^{n_1}...f_k^{n_k}$ and $G=g_1^{m_1}...g_l^{m_l}$ be the prime factorizations. We may assume that the ideals $(f_i)$ and $(g_j)$ are distinct. Then each $(f_i)$ and $(g_j)$ is a principal prime ideal of $K[[x,y]]$ which is preserved by $\xi$. Indeed, the equation
$\xi H =0$ implies the equality in $K[[x,y]]$:
\begin{equation}\label{numer1}\left(\sum _{i=1}^kn_i\xi (f_i)f_1^{n_1}...f_{i}^{n_i-1}...f_k^{n_k}\right)G-F\xi (G)=0
\end{equation}
Dividing the equation\eqref{numer1} by $f_{i}^{n_i-1}$ we find that
$\xi (f_i)$ belongs to the ideal $(f_i)$ (because the ideal $(f_i)$ is prime). Similarly, one proves that $\xi (g_j)\in (g_j)$.

Assume we are in case (1) of Lemma \ref{invar ideals}. Then the above argument and Lemma \ref{invar ideals} imply that $H=x^ny^mu$, where $m,n\in \bbZ $ and $u\in K[[x,y]]$ is a unit. We may assume that $(m,n)\neq (0,0)$ (otherwise replace $H$ by $H-H(0,0)$). That is $H$ is a Laurent power series in $x$ and $y$ with the lowest degree term $x^my^n$. The equation $\xi H=0$ implies that
$$0=\xi _lx^my^n=(ma+nb)x^my^n$$
So we have $ma+nb=0$, i.e. $\lambda =a/b=-n/m \in \bbQ$ - a contradiction.

Assume we are in case (2) of Lemma \ref{invar ideals}. Then similarly $H=y^nu$ where $u\in K[[x,y]]$ is a unit. Again we may assume that $n$ is not zero. The equation $\xi H=0$ implies that
$$0=\xi _ly^n=nay^n$$
i.e. $a=0$ contrary to our assumption. This proves Theorem \ref{easy necessary} in case $charK=0$.

Now assume that $charK=p>0$.

\begin{lemma}\label{first int in char p in p s} Assume that $charK=p>0$. Let $\eta \in Der _KK[[x,y]]$ be an integrable vector field. Then there exists a first integral for $\eta $ in $K[[x,y]]$.
\end{lemma}

\begin{proof}  Let $H=F/G\in FracK[[x,y]]$ be a first integral for $\eta$. Then $G^pH\in K[[x,y]]$ is also such:
$$d(G^pH)=G^pdH\neq 0,\quad \text{and}\quad \eta(G^pH)=G^p\eta(H)=0$$
\end{proof}

Let $F=\sum _{i,j\geq 0}a_{ij}x^iy^j\in K[[x,y]]$ be a first integral for $\xi$.
Since $dF\neq 0$ there exist indices $s,t$ such that
\begin{equation}\label{choose coeff}a_{st}\neq 0\quad \text{and}\quad (s,t)\neq (0,0)\quad \text{in} \quad {\bf F}_p.
\end{equation}

Suppose we are in case \eqref{ss case}.
Choose a pair $s,t$ as in \eqref{choose coeff} with the minimal sum $s+t$. Then the equation $\xi F=0$ implies that
$$\xi _l(a_{st}x^sy^t)=(as+bt)a_{st}x^sy^t=0$$
which means that $as+bt=0$ in $K$, i.e. $\lambda =a/b=-t/s\in {\bf F}_p$.

It remains to show that the case \eqref{non-ss case} cannot occur.
We have
\begin{equation}\label{applic-2} \xi _l(x^iy^j)=a(i+j)x^iy^j+ix^{i-1}y^{j+1}
\end{equation}
Choose a pair of indices $s,t$ as in \eqref{choose coeff} with the minimal sum $s+t$.
Suppose $s+t=0$ in ${\bf F}_p$. Then choose this pair with a minimal value of $s$. We  have $s\neq 0$ in ${\bf F}_p$ and the power series $\xi(F)=0$ will include the nonzero term
$$\xi _l(a_{st}x^sy^t)=a_{st}sx^{s-1}y^{t+1}\neq 0$$
- a contradiction.

If on the other hand $s+t\neq 0$ in ${\bf F}_p$, we take such a pair with a minimal value of $t$. Then the power series $\xi (F)=0$ will include the nonzero term
$$\xi _l(a_{st}x^sy^t)=aa_{st}(s+t)x^sy^t\neq 0$$
- a contradiction.

This completes the proof of Theorem \ref{easy necessary}.
\end{proof}

\section{Poincare linearization theorem}\label{notation for a formal vector field}

We use the notation of Section \ref{form of probl}. We assume in addition that the eigenvalues $a,b$ of the linear operator $\xi _l$ belong to the ground field $K$ (by enlarging $K$ if necessary).
\begin{defn}\label{defn of reson} A monomial $x^my^n$ ($m,n\geq 0$) is called {\rm resonant} if $m+n\geq 2$ and there is an equality $a=ma+nb$ ($a$-resonance) or $b=ma+nb$ ($b$-resonance). More precisely, we call the monomial $a$-resonant or $b$-resonant according to the two cases.
The pair $(a,b)$ is {\rm resonant} (resp. {\rm nonresonant}) if there exists an $a$- or $b$-resonance, (resp. there is no resonance).
\end{defn}

\begin{thm}\label{Poincare thm} Assume that the pair $(a,b)$ is nonresonant. Then there exists a change of variables $z=x+higher$, $w=y+higher$ such that in the coordinates $(z,w)$ the vector field $\xi$ is equal to its linear part: $\xi=\xi_l$.
\end{thm}

\begin{proof} See \cite{Arn} for a semi-simple case or \cite{IlYa} for the general case. The proof there is given for the case $K=\bbC$, but it works for any field, which contains the eigenvalues $a,b$. We present a proof of a more general Theorem \ref{PD} below. 
\end{proof}

\begin{remark} If $charK=p>0$, there always exist resonant monomials, hence Theorem \ref{Poincare thm} is not applicable. Indeed, for example, the monomial $x^{p+1}y^p$ is always $a$-resonant.
\end{remark}

\section{Poincare-Dulac normal form}

Here we recall a general theorem which provides a normal form for a formal vector field even in the presence of a resonance - the Poincare-Dulac normal form. For completeness we also recall the proof. For our purposes
(because of Theorem \ref{easy necessary}) it suffices to treat the case when the linear part $\xi _l$ is diagonal.


\begin{thm}\label{PD} Assume that the linear part $\xi _l$ of the  vector field $\xi$ has the form
$$\xi _l=ax\partial _x+by\partial _y,\quad (b\neq 0)$$
Then there exists a change of variables
$$z(x,y)=x+\text{higher},\quad w(x,y)=y+\text{higher}$$
such that
\begin{equation}\label{poincare dulac form} \xi =\xi _l +N, \quad \xi_l=az\partial _z+bw\partial _w,\quad  N=(?_z)\partial _z+(?_w)\partial _w
\end{equation}
where the power series $(?_z)$ (resp. $(?_w)$) contains only $a$-resonant monomials (resp. $b$-resonant monomials).
\end{thm}

\begin{remark} Theorem \ref{PD} is only useful, if $(a,b)\neq (0,0)$. Indeed, otherwise every monomial $x^my^n$ is both $a$- and $b$-resonant.
\end{remark}

\begin{proof} The power series $z=z(x,y)$ and $w=w(x,y)$ are constructed as a result of an infinite number of steps. Each step eliminates the lowest degree nonresonant monomials which are present after the previous step.
We recall one step in the construction. Suppose at some stage we have arrived at a vector field
$$\xi =A(x,y)\partial _x+B(x,y)\partial _y$$
Write
$$A=A_1(x,y)+...+A_s(x,y)+...,\quad  B=B_1(x,y)+...+B_s(x,y)+...$$ where $A_t,B_t$ are homogeneous polynomials of degree $t$ and assume by induction that for some $s$ the terms $A_t$ and $B_t$ for $t\leq s-1$ consist only of $a$-resonant and $b$-resonant monomials respectively.
We then eliminate one by one the nonresonant monomials in $A_s$ and $B_s$ as follows. Suppose we want to eliminate, for example, a nonzero monomial $a_{m,n}x^my^n$, $m+n=s$, in the term $A_s$. For this we choose new variables in the form
$$z=x+cx^my^n,\quad w=y.$$
Then
$$\begin{array}{rcl}\xi &  =  & [A_1(z,w)+...+A_{s-1}(z,w)+\{A_s(z,w)+c(am+bn-a)z^mw^n\}+higher]\partial _z\\
& & +[B_1(z,w)+...+B_s(z,w)+higher]\partial _w
\end{array}$$
We will be able to find an appropriate $c$ such that $a_{m,n}=-c(am+bn-a)$ if and only if $am+bn-a\neq 0$, i.e. the monomial $x^my^n$ is not $a$-resonant. This proves the theorem.
\end{proof}

\begin{remark} \label{remark on jordan dec new first} It is remarked in \cite{Arn}, that the equation \eqref{poincare dulac form} is the analogue of the Jordan decomposition
for the linear operator $\xi$. Namely, $\xi _l$ is "semi-simple", and $N$ is "nilpotent" part of $\xi$, and $[\xi _l,N]=0$. The last equality exactly means that $N$ contains only the resonant terms.
\end{remark}

\subsection{The total collection of resonant monomials and the structure of the derivation $N$ in case of characteristic zero.}\label{study of n}

\medskip

Assume that $charK=0$.

Let $\xi$, $\xi _l$ and $N$ be as in Theorem \ref{PD}. We would like to understand the total collection of resonant monomials and the structure of the vector field $N$. In case $\lambda =a/b\notin \bbQ$ there are no resonant monomials. So we assume that $\lambda =a/b\in \bbQ$. Multiplying  $\xi$ by a nonzero scalar from $K$ we may and will assume that $a,b\in \bbZ$ and $b>0$.

We consider three cases.

\noindent{\bf Case 1: $a>0$.} In this case there is at most one resonance. It is an $a$-resonance of the form
$$a=0\cdot a+nb,\ n\geq 2$$
or a $b$-resonance of the form
$$b=ma+0\cdot b,\ m\geq 2$$
So the resonant monomials are $w^{a/b}$ (if $n=a/b$ is an integer) or
$z^{b/a}$ (if $m=b/a$ is an integer) respectively. So the two possibilities for the vector field $N$ are
\begin{equation}\label{possib for n 1}N=\alpha w^n\partial _z\quad \text{or}\quad N=\alpha z^m\partial _w\quad \text{where}\quad m,n\geq 2.
\end{equation}
for some $\alpha \in K$.

\noindent{\bf Case 2: $a = 0$.} One may have an $a$-resonance of the form
$$a=m a+0\cdot b,\ m\geq 2$$
and a $b$-resonance of the form
$$b=m\cdot 0+1\cdot b,\ m\geq 1$$
So the resonant monomials in the two cases are $(m,0)$, $m\geq 2$ and
$(m,1)$, $m\geq 1$ respectively. So the vector field $N$ is the sum of terms
\begin{equation}\label{possib for n 2}
N=\alpha z^{m+1}\partial _z+\beta z^mw\partial _w=z^m(\alpha z\partial _z+\beta w\partial _w),\quad \text{where}\quad m\geq 1
\end{equation}
for some $\alpha ,\beta \in K$.

\noindent{\bf Case 3: $a<0$.}
Either an $a$-resonance
$a=ma+nb$ or a $b$-resonance $b=ma+nb$ can occur only if both $m,n\geq 1$. It follows that the vector field $N$ is a sum of the terms
$$z^sw^t(\alpha z\partial _z+\beta w\partial _w),\quad \text{where}\quad
s,t\geq 0,\ s+t\geq 1\quad \text{and}\quad as+bt=0$$
for some $\alpha ,\beta \in K$.

\begin{defn}\label{defn of s first} Let $S\subset \bbZ \times \bbZ$ be the subgroup consisting of pairs
$$S=\{(s,t)\mid   as+bt=0\}$$
Let also $S_+\subset S$ be the subsemigroup
$$S_+=\{(s,t)\in S \mid s,t\geq 0,\ s+t\geq 1\}$$
\end{defn}

 Notice that $(s,t)\in S$ if and only if $\xi _l(z^sw^t)=0$.

\begin{cor} \label{str of n first} Let $\xi$, $\xi _l$, $a$, $b$ and $N$ be as in Theorem \ref{PD}. Assume that $b\neq 0$, $\lambda :=a/b \in \bbQ$ and $\lambda \leq 0$. Then the derivation $N$ has the form
\begin{equation}\label{expr for n over q new first}
N=\sum_{(s,t)\in S_+}z^sw^t(\alpha _{(s,t)}z\partial _z+\beta _{(s,t)}w\partial _w)
\end{equation}
for some set of pairs of coefficients $\{(\alpha _{(s,t)},\beta _{(s,t)})\}_{(s,t)}\subset K$
\end{cor}

\begin{proof} Indeed, the assumptions imply that we are in cases 2 or 3 above.
\end{proof}

\section{Structure of $\xi$-invariant ideals in Poincare-Dulac coordinates}

\begin{prop}\label{useful prop} Assume that the base field $K$ has characteristic zero. Let the vector field $\xi$ be as in Theorem \ref{PD} and let $z,w$ be its Poincare-Dulac coordinates. Also assume that:
In case $\lambda  =a/b\in \bbQ$ and $\lambda >0$, the vector field $\xi$ is not linearizable, that is in the coordinates
$z,w$, $\xi \neq \xi _l$.

Then the following holds:
Suppose that $I\subset K[[z,w]]$ is a principal prime ideal such that $\xi (I)\subset I$. Then $I=(z)$ or $I=(w)$. In particular, $\xi _l(I)\subset I$.
\end{prop}

\begin{proof} For any $G=\sum _{i,j}g_{ij}z^iw^j\in K[[z,w]]$ we define
$supp G:=\{(i,j) \mid g_{ij}\neq 0\}$.

Let $I=(F)$ be a principal prime ideal such that $\xi(I)\subset I$. This means that $F\in K[[z,w]]$ is irreducible and
\begin{equation}\label{preserv ideal} \xi(F) =SF\quad\text{for some}\ S\in K[[z,w]]
\end{equation}
It suffices to show that $F$ is divisible by $z$ or by $w$.

We consider several cases.

\underline{Case 1: $\lambda \notin \bbQ$.}
In this case there are no resonant monomials. So by Theorem \ref{Poincare thm} we have $\xi =az\partial _z+bw\partial _w$. Hence the proposition follows from assertion (1) in Lemma
\ref{invar ideals}.

\underline{Case 2: $\lambda \in \bbQ$, $\lambda \leq 0$.}
By Corollary  \ref{str of n first} we have $\xi =\xi _l +N$, where the derivation $N$ has the form
\begin{equation}\label{expr for n over q new first 1}
N=\sum_{(s,t)\in S_+}z^sw^t(\alpha _{(s,t)}z\partial _z+\beta _{(s,t)}w\partial _w)
\end{equation}
for some set of pairs of coefficients $\{(\alpha _{(s,t)},\beta _{(s,t)})\}_{(s,t)}\subset K$. A monomial $z^mw^n$ is an eigenvector for $\xi _l$ with the eigenvalue $am+bn$. Two distinct monomials of the same total degree are eigenvectors with distinct eigenvalues.

Write $F=F_k+F_{k+1}+...$, $F_k\neq 0$, $k>0$, where the summand $F_l$ is the sum of monomials in $F$ of total degree $l$. By our assumption $\xi F$ is divisible by $F$. So $\xi _lF_k$ is a multiple of $F_k$.
This implies that $F_k$ contains a unique monomial, say $F_k=cz^iw^j$, $i+j=k$, $c\neq 0$.

Assume that $j\neq 0$. Then we claim that $z^t\notin supp F$ for any $t>0$.

Suppose by contradiction that $z^t\in supp F$, for some $t>k$. Let $t$ be minimal such. Then the monomials $z^t$ and $z^iw^j$ are eigenvectors for $\xi _l$ with distinct eigenvalues $at$ and $ai+bj$ respectively.
Put $P(\xi):=\xi -(ai+bj)id$. Then
\begin{equation}\label{notin} z^iw^j\notin supp P(\xi)(F)
\end{equation}
and
\begin{equation}\label{in} z^t\in supp P(\xi)(F),\  \text{but also}\
z^l\notin suppP(\xi)(F) \ \text{for}\  l<t
\end{equation}
But $P(\xi)F=SF$ for some
$S=S_0+S_1+...\in K[[z,w]]$. The formula \eqref{notin} implies that $S_0=0$. On the other hand the formula \eqref{in} forces $S_0\neq 0$ - a contradiction.

If we assume that $i\neq 0$, then similarly one proves that $w^t \notin suppF$ for any $t>0$.

\underline{Case 3: $\lambda \in \bbQ$, $\lambda >0$.} So the eigenvalues $a\neq b$ are rational and positive. This is {\bf Case 1} in Section \ref{study of n}. By our assumption the vector field $N$ is not zero, and without loss of generality we may assume that
$$\xi =(az+\alpha w^n)\partial _z+bw\partial _w$$
for some $0\neq \alpha \in K$ and $n\geq 2$. This happens when $a=nb$ and after multiplying $\xi$ by a constant we may and will assume that $(a,b)=(n,1), n\geq 2$. Define a new grading on the space of polynomials $K[z,w]$ where $\deg z=n$ and $\deg w=1$.
Let
$$K[z,w]=\bigoplus _{s\geq 0}K[z,w]_s$$
where $K[z,w]_s$ is the span of monomials $z^pw^q$, so that $pn+q=s$.

The derivation $\xi =\xi _l+N$ acts of the algebra $K[z,w]$ and preserves the grading. The linear part $\xi _l$ acts on $K[z,w]_s$ as the scalar operator $s\cdot id$ and $N=\alpha w^n\partial _z $ acts on each $K[z,w]_s$ nilpotently. Note that
the monomial $w^j$ is the only $\xi$-eigenvector in $K[z,w]_{j}$ and  $z^p$ generates the $\xi$-module $K[z,w]_{pn}$.

Let $F=F_k+F_{k+1}+F_{k+2}+...,\ F_k\neq 0$ where $F_s\in K[z,w]_s$.

Since $\xi F\in (F)$ we have
\begin{equation}\label{self ref}\xi F=SF
\end{equation}
for some $S=S_0+S_1+...\in K[[z,w]]$, $S_s\in K[z,w]_s$. Then $\xi F_k=S_0F_k$, i.e. $F_k=cw^k$ for some $0\neq c\in K$.

We claim that $F$ is divisible by $w$.
Indeed, assume by contradiction that $z^p\in supp F$ for some $p>0$. Let $p$ be the minimal such power of $z$. Then $pn>k$. There exists a polynomial $P(t)$ such that $z^p\in supp (P(\xi)(F_{pn}))$ and $P(\xi)(F_e)=0$ for any $e<pn$. By assumption we have
$$P(\xi)(F)=TF$$
for some $T\in K[[z,w]]$. Then
$T=T_{pn-k}+T_{pn-k+1}+...\ ,\quad T_s\in K[z,w]_s$
and hence $P(\xi)(F_{pn})=T_{pn-k}F_k$, which is impossible, as $F_k=cw^k$.
\end{proof}

\begin{remark} The condition in Proposition \ref{useful prop} cannot be dropped. Indeed, if $\xi =2x\partial _x+y\partial _y$, then the ideal $I=(x+y^2)$ is a counter example.
\end{remark}

\section{First integrals}

The goal of this section is to prove the following theorem, which together with Theorem \ref{easy necessary} completes the proof of the main Theorem
\ref{main}.

\begin{thm}\label{second main result} Let $\xi$ be an integrable vector field with the
linear part
$$\xi _l=ax\partial _x+by\partial _y,\quad b\neq 0$$
Let $z=x+higher,\ w=y+higher$ be the Poincare-Dulac coordinates for $\xi$, so that
$\xi =az\partial _z+bw\partial _w+N$ (Theorem \ref{PD}). Then there exists a power series $h(z,w)\in K[[z,w]]$ such that
\begin{equation}\label{wanted relation}\xi =h(z,w)(az\partial _z+bw\partial _w).
\end{equation}
\end{thm}


The proof of Theorem \ref{second main result} will take a few steps.

\begin{prop}\label{exist first int in loc} Let $\xi$ be a vector field as in Theorem \ref{second main result}, $z,w$ -- its Poincare-Dulac  coordinates. Let $K[[z,w]]_{(zw)}\subset Frac(K[[z,w]])$ be the subalgebra, which is the localization of $K[[z,w]]$ with respect to the multiplicative system of powers of $zw$. Then there exists a first integral for $\xi$ which belongs to $K[[z,w]]_{(zw)}$.
\end{prop}

\begin{proof} In case $charK=p>0$ we are done by Lemma \ref{first int in char p in p s}.

So assume that $charK=0$. Multiplying $\xi$ by a scalar we may assume that $a$ and $b$ are integers (Theorem \ref{easy necessary}).


If $\xi =az\partial _z+bw\partial _w$, then $z^{b}/w^a\in
K[[z,w]]_{(zw)}$ is a first integral for $\xi$.

Therefore it remains to threat the case where $\xi\neq  az\partial _z+bw\partial _w$. Then Proposition \ref{useful prop} is applicable and we can complete the proof of Proposition \ref{exist first int in loc}. Namely, let
$H=F/G\in Frac K[[z,w]]$ be a first integral for $\xi$. We argue as in the proof of Lemma \ref{invar ideals}: Let $F=f_1^{n_1}...f_k^{n_k}$ and $G=g_1^{m_1}...g_l^{m_l}$ be the prime factorizations. Then each $(f_i)$ and $(g_j)$ is a principal prime ideal of $K[[x,y]]$ and one can show (as in the proof of Lemma \ref{invar ideals}) that they are preserved by $\xi$. Hence Proposition \ref{useful prop} implies that $H=z^sw^tu$ for some $s,t\in \bbZ$ and a unit $u\in K[[z,w]]$, so $H\in K[[z,w]]_{(zw)}$. This proves Proposition \ref{exist first int in loc}.
\end{proof}

\begin{remark} In case $charK=0$ we have shown that in fact {\rm any} first integral for $\xi$ belongs to $K[[z,w]]_{(zw)}$.
\end{remark}

\subsection{Proof of Theorem \ref{second main result} in characteristic zero} Assume that $charK=0$.

Fix a first integral for $\xi$ as in Proposition \ref{exist first int in loc}:
\begin{equation}\label{given f int in loc}
F=\sum _{i,j>N}f_{ij}z^iw^j\in K[[z,w]]_{(zw)}
\end{equation}

 Multiplying $\xi$ by a scalar we may assume that the eigenvalues $a,b\in \bbZ$ (Theorem \ref{easy necessary}) and $b>0$. We consider two cases.

\underline{Case 1: $a>0$.} If $a=b$, the there are no resonant monomials, so by Theorem \ref{Poincare thm} $\xi =az\partial _z+bw\partial _w$ and there is nothing to prove. Otherwise we may assume that $a>b>0$.
Then we are in {\bf Case 1} of Section \ref{study of n} and there is a unique resonant $a$-resonant monomial $w^n$, when $2\leq n:=a/b\in \bbZ$. In that case
\begin{equation}\label{bad case}\xi =(az +\alpha w^n)\partial _z+bw\partial _w
\end{equation}
and we must prove that $\alpha =0$. For each $c\in \bbZ$ put
$$S_c:=\{(i,j)\in \bbZ \times \bbZ \mid ni+j=c\}$$
Let $F=\sum _{c}F_c$, where $suppF_c\subset S_c$. Since $suppF$ is contained in a shifted first quadrant in $\bbZ \times \bbZ$ it follows that for each $c$, $suppF_c$ is a finite set. We have
\begin{equation}\label{oper xi on fc}
\xi (z^iw^j)=(ai+bj)z^iw^j+i\alpha z^{i-1}w^{j+n}=b(ni+j)z^iw^j+i\alpha z^{i-1}w^{j+n}
\end{equation}
Hence the equation $\xi F=0$ implies that $\xi F_c=0$ for every $c$.

Choose $c\in \bbZ$ such that $F_c\neq 0$. Let $(i,j)\in suppF_c$ be the monomial with the biggest  $i$. The formula \eqref{oper xi on fc} implies that $c=ni+j=0$. Then for every  $(i,j)\in suppF_0$ the formula \eqref{oper xi on fc} implies that $i\alpha =0$. So, if we assume that  $\alpha \neq 0$, then $i=0$. That is $suppF=\{(0,0)\}$, i.e. $F$ is a constant and hence not a first integral - a contradiction.

\underline{Case 2: $a\leq 0$.} Then by Corollary \ref{str of n first} $\xi =az\partial _z+bw\partial _w+N$ where
\begin{equation}\label{expr for n over q new first 1}
N=\sum_{(s,t)\in S_+}z^sw^t(\alpha _{(s,t)}z\partial _z+\beta _{(s,t)}w\partial _w)
\end{equation}
for some set of pairs of coefficients $\{(\alpha _{(s,t)},\beta _{(s,t)})\}_{(s,t)}\subset K$. We need to prove that for any $(s,t)\in S_+$ there exists an element $a_{s,t}\in K$ such that
\begin{equation}\label{prop of coeff} a_{s,t}(a,b)=(\alpha _{st} ,\beta _{st})\end{equation}

For each $d\in \bbZ$ define
$$T_d:=\{(i,j)\in \bbZ \times \bbZ \mid ai+bj =d\}
$$
and let $F=\sum _dF_d$, where $suppF_d\subset T_d$. Since $\xi F=0$ the formula \eqref{expr for n over q new first 1} implies that $\xi F_d=0$ for each $d$. Choose $d$ such that $F_d\neq 0$ and let $(i,j)\in supp F_d$ be the monomial with the smallest sum $i+j$. We may and will assume that $(i,j)\neq (0,0)$. Then
$$0=\xi _l(z^iw^j)=(ai+bj)z^iw^j$$
hence $d=ai+bj=0$.

Assume by contradiction that there exists a pair $(\alpha _{st} ,\beta _{st})$ which is not a multiple of $(a,b)$, i.e. $\alpha _{st}b-\beta _{st}a\neq 0$. We can take such a pair with the minimal sum $s+t$. Then the  monomial $z^{i+s}w^{j+t}$ appears in $0=\xi F_d$ with the nonzero coefficient $\alpha _{st}i+\beta _{st}j$ - a contradiction.
This completes the proof of Theorem \ref{second main result} in case $charK=0$.

\subsection{Proof of Theorem \ref{second main result} in characteristic $p>0$}

Now assume that $charK=p>0$ and
$$\xi=az\partial _z+bw\partial _w+N$$
where $(z,w)$ is a system of Poincare-Dulac coordinates for $\xi$; $b\neq 0$ and $N$ is as in Theorem \ref{PD}. We assume that $\xi$ is integrable  (hence there exists a first integral for $\xi$ in $K[[z,w]]$  by Lemma \ref{first int in char p in p s}). Then $\lambda =a/b\in {\bf F}_p$ (Theorem \ref{easy necessary}), so multiplying $\xi$ by a scalar we may assume that $a,b\in {\bf F}_p$. We consider the semi-group
$$T:=\{(s,t)\in \bbZ _{\geq 0}\times \bbZ _{\geq 0} \mid as+bt=0\ (\text{in
${\bf F}_p$})\}$$
Clearly this semi-group contains all nonnegative pairs $(s,t)$ which are divisible by $p$. Let $K[[z,w]]_T\subset K[[z,w]]$ be the subalgebra consisting of power series which contain only monomials $z^sw^t$ such that $(s,t)\in T$. This subalgebra coincides with the algebra $K[[z,w]]^{\xi _l}$ of power series which are annihilated by $\xi _l$.

Also note that $\xi$ preserves the subalgebra $K[[z,w]]_T$ because the derivations $\xi _l$ and $N$ commute. (Explicitly: if a term $z^mw^n\partial _z$ (resp. $z^mw^n\partial _w$) appears in the derivation $N$, then $(m-1,n)\in T$ (resp. $(m,n-1)\in T$).)

For a power series $G\in K[[z,w]]$ we denote by $G_T\in K[[z,w]]_T$ the
 sum of monomials $cz^sw^t$ in $G$, for which  $(s,t)\in T$. We obtain the immediate corollary.

\begin{cor}\label{red to xil} Let $F\in K[[z,w]]$ be a power series such that $\xi F=0$. Then also $\xi F_T=0$.
\end{cor}

\begin{lemma} \label{lemma on red to xil} There exists a first integral for $\xi$ which belongs to $K[[z,w]]_T$.
\end{lemma}

\begin{proof} Let
$$F=\sum _{k,l}c_{k,l}z^kw^l\in K[[z,w]]$$
be a first integral for $\xi$. We may assume that if $c_{k,l}\neq 0$, then the pair $(k,l)$ is not divisible by $p$. By Corollary \ref{red to xil} it suffices to prove that $F_T\neq 0$.

Let $c_{k_0,l_0}\neq 0$ be a coefficient with the smallest sum $k_0+l_0$. Then the equality $\xi F=0$ implies that $\xi _l(x^{k_0,l_0})=0$, i.e. $(k_0,l_0)\in T$. Hence $F_T\neq 0$. This proves the lemma.
\end{proof}

Now we can complete the proof of Theorem \ref{second main result}. It is convenient to consider the two cases.

\medskip

\noindent\underline{Case 1.} Assume that $a=0$ (and $b\neq 0$). Then
$T=\bbZ \times p\bbZ$.

We need to prove that $\xi =h(z,w)w\partial _w$ for some $h(z,w)\in K[[z,w]]$.

The $b$-resonant monomials are of the form $z^mw^{kp+1}$ and the corresponding term in $N$ would be
$$z^mw^{kp+1}\partial _w=z^mw^{kp}(w\partial _w)$$
So we only need to show that $N$ contains no term $z^mw^n\partial _z$ (where $z^mw^n$ is an $a$-resonant monomial, i.e. $(m,n)\in T$).

Let
$$F=\sum _{s,t}c_{s,t}z^sw^t\in K[[z,w]]_T=K[[z,w]]^{\xi _l}=K[[z,w^p]]$$ be a first integral for $\xi$, (Lemma \ref{lemma on red to xil}). Then $\partial _wF=0$. We may assume that $F$ contains no monomials $z^{lp}w^{kp}$.

Assume by contradiction that $N$ contains a term $z^mw^n\partial _z$. Choose the pair $(m,n)$ to be minimal in the lexicographical order. Also let the pair $(s,t)\in suppF$ be minimal in the lexicographical order.  Since $p\nmid s$ the power series $0=\xi F$ contains the term $z^{m+s-1}w^{n+t}$ with a nonzero coefficient. A contradiction.

\medskip
\noindent\underline{Case 2.} $a\neq 0$.
Let us express the derivation
$N$ as the sum
$N=N_0+N_z+N_w$, where
$$N_0=\sum _{k,l\geq 0}z^kw^l(\alpha _{kl}z\partial _z+\beta _{kl}w\partial _w),\quad N_z=\sum _{n\geq 2}\gamma _nw^n\partial _z,\quad
N_w=\sum _{m\geq 2}\delta _mz^m\partial _w$$
for some $\alpha _{kl},\beta _{kl},\gamma _n,\delta _m\in K$. We need to prove that $N_z=N_w=0$ and for each $k,l$ the pair $(\alpha _{kl},\beta _{kl})$ is a multiple of the pair $(a,b)$.

Choose a first integral $F=\sum _{s,t}c_{s,t}z^sw^t$ for $\xi$ which belongs to $K[[z,w]]^{\xi _l}$
(Lemma \ref{lemma on red to xil}). We may assume that $c_{s,t}=0$ whenever
the pair $(s,t)$ is divisible by $p$. This implies (because $a,b\neq 0$) that $c_{s,t}=0$ whenever one of $s$ or $t$ is divisible by $p$. Let $(s_0,t_0)\in suppF$ be the smallest pair in the lexicographical order.

Let $n$ be the smallest such that $\gamma _n\neq 0$. Then the  $(s_0-1,t_0+n)$-coefficient in the power series $0=\xi F$ is $c_{s_0,t_0}s_0\gamma _n\neq 0$ - a contradiction. This proves that $N_z=0$. Similarly, $N_w=0$.

Finally, let $(k_0,l_0)$ be the smallest pair in the lexicographical order such that $(\alpha _{k_0,l_0},\beta _{k_0,l_0})$ is not a multiple of $(a,b)$, i.e. $\alpha _{k_0,l_0}b-\beta _{k_0,l_0}a\neq 0$. Choose $(s_0,t_0)\in suppF$ the smallest in the lexicographical order. Then the $(s_0+k_0,t_0+l_0)$-coefficient in the power series $0=\xi F$ is
$c_{s_0,t_0}s_0\alpha _{k_0,l_0}+t_0\beta _{k_0,l_0}\neq 0$ - a contradiction.

This completes the proof of Theorem \ref{second main result}.

\subsection{Some examples of non-integrable vector fields}

Theorem \ref{second main result} allows to produce many examples
of non-integrable vector fields.

\begin{example}\label{ex non int1} Let $\xi$ vector field with the nonzero linear part
$$\xi _l=ax\partial _x+by\partial _y\neq 0$$
Let $z=x+higher$, $w=y+higher$ be a system of Poicare-Dulac coordinates for $\xi$, so that
$$\xi =az\partial _z+bw\partial _w+N$$
as in Theorem \ref{PD}. Assume that $N$ contains a term $w^n\partial _z$ or $z^m\partial _w$. Then $\xi$ is not integrable.
\end{example}

If $charK=0$, then the situation as in the previous example may occur only if $ab>0$ (Section \ref{study of n}). However in positive characteristic it is easy to produce such examples for any $(a,b)\neq (0,0)$.

\begin{example}\label{ex non int2} Let $charK=p$ and take $\xi=ax\partial _x+by\partial _y+xy^p\partial _x$ with $(a,b)\neq (0,0)$. The monomial $xy^p$ is $a$-resonant, hence $(x,y)$ is a system of Poincare-Dulac coordinates for $\xi$. But $\xi =(a+y^p)x\partial _x+by\partial _y$ is not a multiple of $ax\partial _x+by\partial _y$, hence $\xi$ is not integrable
by Theorem \ref{second main result}.
\end{example}

More examples of non-integrable vector fields in characteristic $p>0$ can be produced using Proposition \ref{crit for exist of f int in char p new}. 

\section{An application}

Let $R$ be a commutative domain in characteristic zero which is finitely generated over $\bbZ$, $K$ its quotient field. Given power series $f(x,y),g(x,y)\in R[[x,y]]$ we consider the vector field $\xi =f(x,y)\partial _x+g(x,y)\partial _y$ as a derivation of the ring $K[[x,y]]$.

Given a maximal ideal $\mathfrak{m}$ with the (finite) residue field 
$k_{\mathfrak{m}}$ denote by $\xi _\mathfrak{m}$ the reduction of the vector field $\xi$ modulo $\mathfrak{m}$. So $\xi _{\mathfrak{m}}$ is a derivation of the ring $k_\mathfrak{m}[[x,y]]$. 

Assume that $f(x,y)=ax+higher$ and $g(x,y)=by+higher$, where $b\neq 0$.

We say that some property holds for {\it almost all} maximal ideals $\mathfrak{m}\subset R$ if it holds for all $\mathfrak{m}$ in a non-empty 
open Zariski subset of $\mathrm{Spec}R$.

\begin{thm}\label{thm applic}  Assume that for almost all maximal ideals $\mathfrak{m}$ the vector field $\xi _{\mathrm{m}}$ is integrable. Then $\xi$ is integrable.
\end{thm}

\begin{proof} Let $z=z(x,y),$ $w=w(x,y)\in K[[x,y]]$ be a system of Poincare-Dulac coordinates for $\xi$ so that
$\xi =az\partial_z+bw\partial _w+N$
as in Theorem \ref{PD}. Also for a maximal ideal $\mathfrak{m}$  let $z_{\mathfrak{m}}(x,y),w_{\mathfrak{m}}(x,y)\in k_{\mathfrak{m}}[[x,y]]$ be a system of Poincare-Dulac coordinates for the reduction $\xi _{\mathfrak{m}}$.

In the process of the construction of the power series $z(x,y),w(x,y)\in K[[x,y]]$ at each step a finite number of primes may be inverted. So we do not know if for a fixed maximal ideal $\mathfrak{m}$, the power series $z_{\mathfrak{m}}$ and $w_{\mathfrak{m}}$ can be taken to be the reductions of $z$ and $w$ respectively. Moreover, we do not even know if the power series $z,w$ are reducible modulo any maximal ideal $\mathfrak{m}$.

However, for any fixed natural number $M$ and for almost all $\mathfrak{m}$ the reduction modulo $\mathfrak{m}$ of the first $M$ terms of the power series $z$ and $w$ will coincide with the corresponding terms of the power series $z_{\mathfrak{m}}$ and $w_{\mathfrak{m}}$. And this suffices to prove the theorem. The proof is based on Theorem \ref{second main result}. 

First we claim that the ratio $\lambda =a/b$ belongs to $\bbQ$. Indeed, by Theorem \ref{easy necessary} if $\xi _{\mathfrak{m}}$ is integrable, then the reduction $\lambda _{\mathfrak{m}}=a_{\mathfrak{m}}/b_{\mathfrak{m}}\in {\bf F}_p$, where $p$ is the characteristic of $k_{\mathfrak{m}}$. So for almost all $\mathfrak{m}$ the reduction $\lambda _{\mathfrak{m}}$ belongs to the prime field. It follow from Lemma \ref{chebotarev} (applied with $S=R[1/b]$) that $\lambda \in \bbQ$. Multiplying  $\xi$ by $b^{-1}$ we may assume that $a,b\in \bbQ$.

Recall that the derivation $N$ is the sum of the derivation
$$N_0=\sum _{s,t\geq 0}z^sw^t(\alpha _{st}z\partial _z+\beta _{st}w\partial _w)$$
and at most one term $cw^n\partial _z$ or $cz^m\partial _w$, $c\neq 0$, which can only occur when $ab>0$ (Section \ref{study of n}). This additional term, if present, will survive modulo almost all $\mathfrak{m}$  and will prevent the vector field $\xi _{\mathfrak{m}}$ to be integrable by Theorem \ref{second main result}. Hence we may assume that $N=N_0$.

The vector field $\xi$ is integrable if and only if the pair of coefficients $(\alpha _{st},\beta _{st})$ is a multiple of the pair $(a,b)$ (Theorem \ref{second main result}). The same criterion holds for the reduced vector field $\xi _{\mathfrak{m}}$. Suppose that for some pair of indices $s,t$, $(\alpha _{st},\beta _{st})$ is not a multiple of the pair $(a,b)$, i.e.
\begin{equation}\label{not propor}a\beta _{s,t}-b\alpha _{s,t}\neq 0
\end{equation}
Then this inequality will survive modulo almost all ${\mathfrak{m}}$'s and hence the corresponding $\xi _{\mathfrak{m}}$ will not be integrable (Theorem \ref{second main result}) - a contradiction.
\end{proof}

\begin{remark} Theorem \ref{thm applic} is not new. Modulo Proposition   \ref{crit for exist of f int in char p new} it follows from \cite[Prop. II.1.3]{McQ}. 
\end{remark}

\begin{remark} The inverse implication in Theorem \ref{thm applic} is false in general. 
Take $R=\bbZ$, $\xi =x(\partial _x+y\partial _y)$. This vector field is 
integrable: $F(x,y)=ye^{-x}\in \bbQ [[x,y]]$ is a first integral. But the reduction $\xi _p$ is not integrable for any prime $p$ (see Proposition \ref{crit for exist of f int in char p new} below).
\end{remark}

\begin{quest} In the situation of Theorem \ref{thm applic} is there a first integral for $\xi$ which is reducible modulo almost all maximal ideals $\mathfrak{m}$ (to a first integral of $\xi _{\mathfrak{m}}$)?
\end{quest}

\begin{lemma}\label{chebotarev} Let $S$ be a commutative domain in characteristic zero which is finitely generated over $\bbZ$, $\lambda \in S$ an element whose image $\lambda _{\mathfrak{m}}$ belongs to the prime field ${\bf F}_p$ for almost all maximal ideals ${\mathfrak{m}}$. Then $\lambda \in \bbQ$. 
\end{lemma}

\begin{proof} Suppose that $\lambda$ is transcendental. Then it defines a dominant map $\phi :\mathrm{Spec}S\to \mathrm{Spec}\bbZ[t]$, so the image of $\phi$ contains a nonempty open subset. The set of maximal ideals $\mathfrak{n}\subset \bbZ [t]$, such that the corresponding residue $t_{\mathfrak{n}}$ is not in the prime field, is dense in $\mathrm{Spec}\bbZ[t]$. This implies that the residue $\lambda _{\mathfrak{m}}$ is not in the prime field, for a dense set of maximal ideals $\mathfrak{m}$ - a contradiction.

Let $\lambda$ be algebraic over $\bbQ$ with the irreducible polynomial $f(t)\in \bbZ [t]$. This defines the dominant morphism $\mathrm{Spec}S\to \mathrm{Spec}\bbZ[t]/(f(t))$, $\lambda \mapsto \bar{t}$. If the degree of $f(t)$ is greater than $1$, then by Chebotarev density theorem the residue $\bar{t}_{\mathfrak{n}}$ of $\bar{t}$ is not in the prime field for infinitely many maximal ideals $\mathfrak{n}\subset \bbZ [t]/(f(t))$. As before this implies that the residue $\lambda _{\mathfrak{m}}$ is not in the prime field, for a dense set of maximal ideals $\mathfrak{m}$ - a contradiction.
\end{proof}

\section{Appendix: Vector fields in finite characteristic}

The results collected in this appendix should be well known. We present them here in order to give a different perspective on the integrability of vector fields in positive characteristic and to relate our 
Theorem \ref{thm applic} to an earlier result of McQuillan \cite[Prop. II.1.3]{McQ}

Let $A$ be a ring of finite characteristic $p$ and let $\eta$ be its derivation. For $a,b\in A$ the Leibnitz rule implies the identity
\begin{equation}\label{leibnitz}
\eta ^p(ab)=\sum _{i=0}^p{p\choose i}\eta ^i(a)\eta ^{p-i}(b)=\eta ^p(a)b+a\eta ^p(b)
\end{equation}
So the $p$-th power $\eta ^p$ is also a derivation of $A$.

The following lemma (attributed to Deligne) is proved in [Ka]

\begin{lemma}\label{deligne's lemma} Let $E$ be an associative ring of characteristic $p$, $a$ and $D$ two elements of $E$. For each integer $n\geq 0$ put
$$a^{(n)}:=(\mathrm{Ad}D)^n(a)=\underbrace{[D,[D,...[D}_{\text{$n$ times}},a]...]]$$
Suppose that the elements $a^{(n)}$, $n\geq 0$ mutually commute. Then we have
\begin{equation}\label{deligne's formula}
(aD)^p=a^pD^p-a(a^{p-1})^{(p-1)}D
\end{equation}
\end{lemma}

\begin{remark} In [Ka] the formula \eqref{deligne's formula} appeared with the plus sign. Katz then posted a correction on his home page.
\end{remark}

Assume now that in the above setting the algebra $A$ is commutative and let $E\subset End _{{\bf F}_p}(A)$ be the subring generated by multiplications by elements of $A$ and the derivation $\eta$. Setting $a\in A$ and $D=\eta$ in Lemma \ref{deligne's lemma} we have
$a^{(n)}=(\mathrm{Ad}(\eta))^n(a)=\eta ^n(a)$, hence the formula \eqref{deligne's formula} becomes
\begin{equation}\label{our deligne's formula}
(a\eta)^p=a^p\eta ^p-a\eta ^{p-1}(a^{p-1})\eta
\end{equation}

\begin{defn} A derivation $\eta$ is {\rm $p$-stable} if
\begin{equation}\label{p-stable} \eta ^p=\phi \eta
\end{equation}
for some $\phi \in A$.
\end{defn}

Let us return to our setup and interpret the existence of a first integral as the $p$-stability of the derivation. Namely, let now $A$ be the algebra of power series $K[[x,y]]$ for a field $K$ of characteristic $p$. Consider a nonzero $K$-linear derivation $\eta $ of $K[[x,y]]$ also as a derivation of the field of fractions $F:=FracK[[x,y]]$. Note that the field $F$ is a purely inseparable extension of degree $p^2$ of its subfield $F':=FracK[[x^p,y^p]]$. The derivation $\eta $ of $F$ is $F'$-linear. Consider the field $F^\eta =\{\alpha \in F\mid \eta \alpha =0\}$ of $\eta$-invariants. This is a subfield of $F$, which contains $F'$. Therefore $F^\eta =F'$ or $[F^\eta :F']=p$. There exists a first integral for $\eta$ (Definition \ref{defn of first integral}) if and only if $F^\eta \neq F'$.

\begin{prop}\label{crit for exist of f int in char p new} The following conditions are equivalent:

(1) There exists a first integral for $\eta$.

(2) $\eta ^p=\psi \eta$ for some $\psi \in F$.
\end{prop}

\begin{proof} We consider $F$ as a vector space of dimension $p^2$ over $F'$ and $\eta \in End_{F'}F$.

(2)$\Rightarrow$(1). Assume that $\eta ^p=\phi \eta$ for some $\phi \in F$. We need to prove that $\dim _{F'}\ker \eta >1$. Assume by contradiction, that $\ker \eta =F'$. This implies that $\phi \neq 0$. Indeed, $\dim \ker \eta =1$ and $\eta ^p=0$ is impossible for a linear operator $\eta $ on a $p^2$-dimensional vector space.

Next we claim that $\phi \in F'$. Indeed, we have $0=\eta ^p-\phi \eta =(\eta ^{p-1}-\phi)\eta$ and $\ker \eta \neq F$, therefore $\ker(\eta  ^{p-1}-\phi)\neq 0$. Now,
$$\ker (\eta ^{p-1}-\phi)\subset \ker (\eta ^p-\eta \phi)=\ker(\eta ^p-\phi \eta -\eta  (\phi))=\ker \eta (\phi)$$
So $\ker (\eta (\phi))\neq 0$, which means that $\eta (\phi)=0$ and hence by our assumption $\phi \in F'$.

It follows that the $F'$-linear operator $\xi$ is a root of the separable polynomial  $t^p-\phi t\in F'[t]$. Let $F'\subset L$ be the splitting field of $t^p-\phi t$. For a contradiction it suffices to show that the $L$-linear operator $\eta$ on $F_L:=L\otimes _{F'}F$ has $p$-dimensional kernel. Since the field extensions $L/F'$ and $F/F'$ are separable and purely inseparable respectively, it follows that the ring $F_L$ is a field \cite[Ch. II, Sect. 15]{ZarSam}.

Because the operator $\eta$ is a root of a separable polynomial, its action on $F_L$ is diagonalizable with the eigenvalues contained in the set $S$ of roots of $t^p-\phi t$:
$$S=\{e \theta \mid e\in {\bf F}_p\}$$
where $\theta $ is a fixed $p-1$-st root of $\phi$. Note that $S$ is an additive group. Let $s,s'\in S$  and $h,h'\in F_L$ be the corresponding eigenvectors. Then $hh'$ is also an eigenvector with eigenvalue $s+s'$.  (because $\eta $ is a derivation). It follows that every $s\in S$ is an eigenvalue of $\eta $ and all the eigenspaces have the same dimension. In particular, $\dim \ker \eta =p$.

Let us prove that $(1)\Rightarrow (2)$. Assuming (1) we have $[F^\eta :F']=p$. To prove (2) we may replace $\eta $ by any nonzero multiple $\phi \eta$, $\phi \in F$. Let $a\in F$ be such that $\eta (a)\neq 0$. Then $a\eta (a)^{-1}\eta (a)=a$. Therefore after replacing $\eta$ by $a\eta (a)^{-1}\eta$ we may assume that $\eta $ has eigenvalue $1$. If $0\neq e\in F$, $\eta (e)=e$, then $F^{\eta} e$ consists of $\eta$-invariant vectors. Hence the $1$-eigenspace of $\eta $ has dimension $\geq p$ (over $F'$).

Since $\eta$ is a derivation the eigenvalues of $\eta $ form an additive group. Hence every $\lambda \in {\bf F}_p$ is an $\eta$-eigenvalue and the same argument as above shows that for every $\lambda \in {\bf F}_p$ the $\lambda $-eigenspace of $\eta$ has dimension $\geq p$ (over $F'$). The dimension count shows that every eigenvalue of $\eta$ has the same multiplicity, $\eta$ is semisimple, and $\eta ^p=\eta$.
\end{proof}

\end{document}